\documentclass[11pt]{amsart}
\usepackage{natbib}
\usepackage{amsmath, mathrsfs}
\usepackage{amssymb}
\usepackage{hyperref}
\usepackage{enumerate}

\usepackage{latexsym,array}
\usepackage{amsfonts}
\usepackage{shadow}

\usepackage{tikz, tikz-cd}
\tikzset{
	commutative diagrams/.cd,
	arrow style=tikz,
	diagrams={>=latex}}
\usetikzlibrary{matrix, arrows, positioning, shapes, shapes.multipart}
\usepackage{rotating}
\usepackage{tabularx}
\usepackage[english]{babel}
\usepackage{graphicx}
\usepackage[section]{placeins}

\tikzstyle{decision} = [diamond, draw, fill=gray!15, 
    text width=5em, text badly centered, node distance=3cm, inner sep=0pt]
\tikzstyle{block} = [rectangle, draw, fill=gray!15, 
    text width=10.5em, text centered, rounded corners, minimum height=4em]
    \tikzstyle{blueblock} = [rectangle, draw, fill=gray!10!blue!25, 
    text width=10.5em, text centered, rounded corners, minimum height=4em]
\tikzstyle{line} = [draw, -latex']
\tikzstyle{cloud} = [draw, ellipse,fill=gray!40, node distance=3cm, 
    minimum height=4em]

\newcommand{\dd }{\,{\rm d}}

\newcommand{\op}{\rm{op}}

\newcommand{\fF}{\mathfrak{F}}
\newcommand{\bP}{\mathbb{P}}

\newcommand{\C}{\mathbb{C}}
\newcommand{\N}{\mathbb{N}}
\newcommand{\R}{\mathbb{R}}

\newcommand{\M}{{\rm{M}}}

\newcommand{\Aut}{{\rm{Aut}}}

\newcommand{\CP}{{\rm{CP}}}

\renewcommand{\M}{{\rm{M}}}
\newcommand{\B}{{\rm{B}}}

\renewcommand{\S}{{\rm{S}}}
\newcommand{\BB}{{\mathcal{B}}}

\newcommand{\SL}{{\rm{SL}}}
\newcommand{\GL}{{\rm{GL}}}

\newcommand{\id}{{\rm{id}}}

\renewcommand{\span}{{\operatorname{span}}}

\newcommand{\botimes}{\bar{\otimes}}

\newtheorem{Pa}{Paper}[section]
\newtheorem{Tm}[Pa]{{\bf Theorem}}
\newtheorem{La}[Pa]{{\bf Lemma}}
\newtheorem{Dn}[Pa]{{\bf Definition}}
\newtheorem{Cy}[Pa]{{\bf Corollary}}

\newtheorem{Rk}[Pa]{{\bf Remark}}
\newtheorem{Pn}[Pa]{{\bf Proposition}}

\newtheorem{Ex}[Pa]{{\bf Example}}

\tikzset{node distance=2cm, auto}

\date{}

\title[SAT spaces and a Noncommutative Nevo--Zimmer Factor Theorem]{SAT spaces and a Noncommutative Nevo--Zimmer Factor Theorem}
\author{Uri Bader}
\address{Department of Mathematics\\ Weizmann Institute of Science\\Rehovot 7610001, Israel}
\email{bader@weizmann.ac.il}

\author{Guy Salomon}
\address{School of Mathematical Sciences\\ Holon Institute of Technology \\ Holon \\ Israel}
\email{guysal@hit.ac.il}


\begin{document}
\begin{abstract} 
We introduce and study \emph{$B$-states}, namely normal $G$-equi\-variant unital completely positive maps on $G$-von Neumann algebras into $L^\infty(B)$, and we focus on the case where $B$ is a strongly approximately transitive (SAT) $G$-space. Our first main result is that, for every $G$-von Neumann algebra $M$ and every probability measure $\nu$ representing the measure class of $B$, composition with $\nu$ induces an order isomorphism from the cone of normal maps $\CP_G^{\mathrm n}(M,L^\infty(B))$ onto its image in $M_*^+$. As a consequence, an ergodic $G$-von Neumann algebra admits at most one normal $G$-equivariant UCP map into $L^\infty(B)$.

We apply this framework to prove a noncommutative Nevo--Zimmer factor theorem. Let $G$ be a connected semisimple Lie group of real rank at least two, with finite center and no compact factors, and let $P<G$ be a minimal parabolic subgroup. Given a normal faithful invariant irreducibly ergodic UCP map $\varphi:M\to\B(H)$ and a $G$-invariant von Neumann subalgebra $N\subseteq L^\infty(G/P)\bar\otimes M$ containing $1\otimes M^G$, we show that its boundary algebra is of the form $L^\infty(G/Q)$ for a parabolic subgroup $P\leq Q\leq G$. Moreover, for every vector state of $\varphi$ there is a normal $G$-equivariant conditional expectation $N\to L^\infty(G/Q)$ preserving the corresponding scalar state. In particular, $Q=G$ precisely when the restricted operator-valued state is $G$-invariant. 
\end{abstract}

\maketitle
\section{Introduction}

This paper is an addendum to the growing literature on noncommutative ergodic theory.
Our aim is twofold: to study $B$-spaces, either commutative or noncommutative objects associated with 
the notion of a \emph{SAT-action},
and to apply this study to obtain a \emph{factor theorem} à la Nevo--Zimmer.
We will describe both goals below, starting with the second one,
after first overviewing Furstenberg's theory of stationary spaces
from an operator theoretic viewpoint.

Let $G$ be a locally compact second countable (hereafter, \emph{lcsc}) topological group and fix a probability measure $\mu$ on $G$, in the Haar measure class\footnote{More generally, it is enough that the closed semigroup generated by the support of $\mu$ is $G$ and that some convolution power of $\mu$ is absolutely continuous with respect to the Haar measure.}. 
In this context, a stationary space (or a $(G,\mu)$-space) is a couple $(Y,\nu_Y)$ where $Y$ is a standard Borel space endowed with a $G$-action, and $\nu_Y$ is a $\mu$-stationary measure, that is $\mu*\nu_Y=\nu_Y$.
Furstenberg's fundamental result is that
there exists a stationary space $(B,\nu_B)$, now called the \emph{Furstenberg-Poisson boundary} of $(G,\mu)$, such that every stationary space $(Y,\nu_Y)$ admits a $G$-equivariant normal UCP map $\phi_Y:L^\infty(Y)\to L^\infty(B)$
such that $\nu_Y=\nu_B\circ \phi_Y$,
in a functorial way, that is, for a $G$-map of stationary spaces $f:Y\to Z$ such that $\nu_Z=f_*\nu_Y$, we get $\phi_Z=\phi_Y \circ f^*$, where $f^*:L^\infty(Z)\to L^\infty(Y)$ is the corresponding von Neumann algebra morphism.
For $B$ itself, we have $\phi_B=\id_{L^\infty(B)}$.

\begin{Rk}\em
In Furstenberg's terminology, the normal UCP map $\phi_Y$ is the \emph{Poisson transform} associated with $Y$, a dual object to the corresponding \emph{boundary map}.
\end{Rk}

For a $G$-factor $f:B\to C$, we get that $\phi_C=f^*$ is a von Neumann algebra embedding.
Such stationary spaces are called \emph{boundaries}.
Every stationary space $Y$ admits a unique maximal boundary factor $Y\to \BB(Y)$, which could be identified with the \emph{multiplicative domain} of $\phi_Y$.\\

The above extends to the noncommutative setup.
A stationary von Neumann algebra is a couple $(M,\sigma_M)$ where $M$ is a $G$-von Neumann algebra\footnote{That is, a von Neumann algebra endowed with a w*-continuous action of $G$ by automorphisms.}, and $\sigma_M$ is a faithful normal stationary state, that is, $\mu*\sigma_M=\sigma_M$.
Indeed, every such couple $(M,\sigma_M)$ admits a $G$-equivariant normal UCP map $\phi_M:M\to L^\infty(B)$ such that $\sigma_M=\nu_B\circ \phi_M$, in a functorial way.
Again, every stationary von Neumann algebra $(M,\sigma_M)$ admits a maximal boundary factor $\BB(M)\subseteq M$, which is the multiplicative domain of $\phi_M$.
Note that, since $\sigma_M$ is faithful, $\phi_M$ restricts to an isomorphism from $\BB(M)$ to its image $L^\infty(C) \subseteq L^\infty(B)$ for some boundary $B\to C$.
Note also the abuse of notation enabling us to identify $\BB(L^\infty(Y))\cong L^\infty(\BB(Y))$ for a stationary space $Y$.

Assume now that $G$ is a connected simple Lie group of higher rank\footnote{That is, real rank at least two.} with finite center.
Then we may identify $B=G/P$, where $P<G$ is a minimal parabolic subgroup, and write $\nu_{G/P}$ for its stationary boundary measure.
For $P\leq Q\leq G$, write $\nu_{G/Q}$ for the pushforward of $\nu_{G/P}$ to $G/Q$.
A fundamental result of Nevo--Zimmer \cite[Theorem 1]{NevoZimmer02Annals}
asserts that for every ergodic stationary space $(Y,\nu_Y)$ which is not measure preserving\footnote{That is, $\nu_Y$ is not $G$-invariant.}, the maximal boundary factor $\BB(Y)$ is non trivial, thus of the form $G/Q$, where $P\leq Q\lneq G$ is a proper parabolic subgroup.
This result was remarkably extended to the noncommutative setup by Boutonnet--Houdayer.

\begin{Tm}[{\cite[Theorem~5.1]{BoutonnetHoudayer21}}]
    Assume $\mu$ is $K$-invariant for a maximal compact subgroup $K<G$.
    If $(M,\sigma_M)$ is an ergodic stationary $G$-von Neumann algebra
    and $\sigma_M$ fails to be $G$-invariant, there is a parabolic
    subgroup $P\leq Q\lneq G$ and a normal unital $G$-equivariant
    $*$-embedding $\theta:L^\infty(G/Q)\to M$ with
    $\sigma_M\circ\theta=\nu_{G/Q}$.
\end{Tm}

By functoriality, $\phi_M\circ\theta$ is the pullback along $G/P\to G/Q$, so the image of $\theta$ lies in $\BB(M)$.

Back to the commutative setup, under a certain ergodicity condition, Nevo--Zimmer obtained a sharper theorem in \cite{NevoZimmer02}, stating that the factor map $Y\to\BB(Y)$ is relatively measure preserving, that is, there is a $G$-equivariant conditional expectation $\pi:L^\infty(Y)\to L^\infty(\BB(Y))$ such that $\phi_Y=\phi_{\BB(Y)}\circ \pi$, or equivalently $\nu_Y=\nu_{\BB(Y)}\circ \pi$ (this is indeed sharper, as the triviality of $\BB(Y)$ implies the $G$-invariance of $\nu_Y$).
We will not spell out the exact ergodicity condition alluded to above, rather recall the following.
For every ergodic probability measure preserving (hereafter, \emph{pmp}) action of $G$ on $(X,m)$, this condition is satisfied by $(X\times G/P,m\times \nu_{G/P})$ and any of its factors.
Summarizing the above, we get the following.

\begin{Tm}[{\cite{NevoZimmer02}}] \label{Tm:classicNZ}
    Let $G$ be a connected simple Lie group of higher rank with finite center.
    Let $(X,m)$ be an ergodic pmp $G$-space, let $(Y,\nu_Y)$ be a factor of $(X\times G/P,m\times \nu_{G/P})$
    and identify $\BB(Y)=G/Q$, where $P\leq Q \leq G$ is a parabolic subgroup (with $Q \lneq G$ iff $\nu_Y$ is not $G$-invariant).
    Then there exists a $G$-equivariant conditional expectation $E:L^\infty(Y)\to L^\infty(G/Q)$ such that $\phi_Y=\phi_{G/Q}\circ E$.
\end{Tm}  

We contribute the following noncommutative version of the above.

\begin{Tm} \label{Tm:NZ}
   Let $M$ be a $G$-von Neumann algebra and let $\rho$ be a $G$-invariant ergodic normal faithful state on $M$.
   Let $N \subseteq L^\infty(G/P) \,{\botimes}\, M$ be a $G$-invariant von Neumann subalgebra, set $\sigma := \left(\nu_{G/P} \otimes \rho \right)|_N$
   and identify $\BB(N)=L^\infty(G/Q)$, where $P\leq Q \leq G$ is a parabolic subgroup (proper iff $\sigma$ is not $G$-invariant).
Then there exists a $G$-equivariant conditional expectation $E:N\to L^\infty(G/Q)$ such that $\sigma=\nu_{G/Q}\circ E$.
\end{Tm}

In fact, Theorem~\ref{Tm:ncNZ} below extends this result to
operator-valued invariant normal UCP maps.
It is easy to deduce from Theorem~\ref{Tm:classicNZ} that if $Y$ is an intermediate factor,
$X\times G/P\to Y \to X$, then $Y=X\times G/Q$.
That is the \emph{Nevo-Stuck-Zimmer intermediate factor theorem}.

An easy argument applied to Theorem~\ref{Tm:NZ} yields the corresponding intermediate factor theorem in our noncommutative setting, without any traciality assumption. A related result for product groups and tracial von Neumann algebras was recently obtained by Amrutam, Jiang, and Zhou~\cite{AmrutamJiangZhou25}.

\begin{Cy}[Intermediate factor theorem]\label{Cy:ncIFT}
    Under the assumptions of Theorem~\ref{Tm:NZ}, suppose further
    that $1_{L^\infty(G/P)}\otimes M\subseteq N$. Then
    \[
        N=L^\infty(G/Q)\botimes M,
    \]
    where $P\leq Q\leq G$ is the parabolic subgroup such that
    $\BB(N)=L^\infty(G/Q)\botimes\C1_M$.
\end{Cy}

For the proof of Theorem~\ref{Tm:NZ}, we develop the general theory of $(G,B)$-algebras, which we view as important, even aside from this immediate application.
In the rest of the introduction, we will elaborate on this theory.\\

Let $G$ be again a general lcsc group, and let $B$ be a $G$-Lebesgue space,
that is, a standard Borel space endowed with a $G$-action such that the action map $G\times B\to B$ is measurable and with a $G$-invariant \emph{measure class}.
A $B$-state on a $G$-von Neumann algebra $M$ is a normal $G$-equivariant UCP map $M\to L^\infty(B)$.
We denote by $\S_B(M)$ the convex space of all $B$-states on $M$.
Given a probability measure $\nu$ on $B$, representing the given measure class,
we define
$\pi_\nu:\S_B(M)\to\S_{\mathrm n}(M)$ by $\Phi\mapsto\nu\circ\Phi$.
Here $\S_{\mathrm n}(M)$ denotes the space of normal states on $M$.
We denote the image of $\pi_\nu$ by $\S_\nu(M)$.

When $(B,\nu_B)$ is the Furstenberg--Poisson boundary of $G$
(with respect to a fixed probability measure $\mu$, as discussed above),
Furstenberg's theory described above implies that $\pi_{\nu_B}$ is an isomorphism onto $\S_{\nu_B}(M)$, which is the space of normal stationary states on $M$.
For every probability measure $\nu$ on $B$ equivalent to $\nu_B$, the map $\pi_\nu$ is again an affine isomorphism onto its image $\S_\nu(M)$.
This follows from Theorem~\ref{Tm:SAT} below, as the Furstenberg--Poisson boundary is a SAT space; see Example~\ref{Ex:Poisson_is_SAT} below.

\begin{Dn}[{\cite{Jaworski94}}]
    The $G$-Lebesgue space $B$ is said to be 
    {\em strongly approximately transitive}, or \emph{SAT}, if for a fixed (equivalently, for every)
    probability measure $\nu$ on $B$ representing the given measure class, and for every measurable $A\subset B$ with $\nu(A)<1$, there is a sequence $(g_n)$ in $G$ such that $\nu(g_nA)\to 0$ as $n\to\infty$, that is,
    \[ 0\in \overline{\{\nu(gA)\mid g\in G\}}. \] 
\end{Dn}

\begin{Tm} \label{Tm:SAT}
    Assume that $B$ is SAT.
    Then $\pi_\nu:\S_B(M)\to \S_\nu(M)$
   is an affine isomorphism for every $G$-von Neumann algebra $M$ and every probability measure $\nu$ on $B$, representing the given measure class.  
\end{Tm} 

A $(G,B)$-von Neumann algebra is a couple $(M,\Phi)$, where $M$ is a $G$-von Neumann algebra and $\Phi\in\S_B(M)$ is faithful.
We say that $(M,\Phi)$ is ergodic if $M^G=\C1_M$.

We view the theory of $(G,B)$-von Neumann algebras as the study of $G$-von Neumann algebras \emph{over} $B$.
When $B$ is a singleton, we retrieve the theory of von Neumann algebras with an invariant state, and when $B$ is the Furstenberg--Poisson boundary, we retrieve the theory of stationary von Neumann algebras.
Both cases above are examples of theories over a SAT base space $B$, and the theory seems to be better behaved in this setup.

Having a general theory of $(G,B)$-algebras allows operations such as base change.
For example, given a faithful normal $G$-equivariant UCP map $\pi:L^\infty(B)\to L^\infty(C)$,
upon composition, we get a $(G,C)$-structure on every $(G,B)$-von Neumann algebra.
If $\pi$ is $H$-equivariant with respect to a closed subgroup $H<G$, we get an $(H,C)$-structure in the same way.
Composition with a normal equivariant UCP map always gives a $C$-state, and we will use this in Section~\ref{Sec:Nevo-Zimmer}.

\subsection*{The structure of the paper}

In addition to the introduction, the paper contains three further sections, which we now briefly describe. Section~\ref{Sec:Satic} introduces SAT actions and proves the order isomorphism and uniqueness theorems for $B$-states. In Section~\ref{Sec:Nevo-Zimmer}, we discuss ergodic states and ergodic UCP maps and prove the Noncommutative Nevo--Zimmer Theorem. Finally, in Section~\ref{Sec:Geometric_View}, we offer a geometric perspective on the decomposition used in the proof of the Noncommutative Nevo--Zimmer Theorem.

\subsection*{Acknowledgment}
We are grateful to Cyril Houdayer for helpful discussions.

\subsection*{AI disclosure}
This paper, together with some additional material, was written 100\% by humans prior to the AI revolution and completed before the end of 2024. We delayed its release while developing extensions of its ideas and machinery, ultimately moving those developments into a separate paper. Just before publication, we used an AI tool only to check its accuracy.

\section{SAT actions and SAT $B$-states}\label{Sec:Satic}

In this section we study SAT actions and SAT $B$-states.
In particular, we will prove Theorem~\ref{Tm:SAT} and the uniqueness theorem, Theorem~\ref{Tm:unique_B_state}.

\subsection{Examples of SAT actions}

We start with some examples of SAT actions.

\begin{Ex}\label{Ex:R^d_is_SAT}\em
    Let $B$ be the affine space $\R^d$, endowed with the Lebesgue measure class.
    Let $G$ be a group acting on $B$ by affine transformations, containing the entire subgroup of translations and a contracting linear element $s$.
    We claim that $B$ is a SAT $G$ space.
    Fix a probability measure $\nu$ representing the Lebesgue measure
    class and a measurable set $A\subseteq B$ with $\nu(A)<1$. Denote
    Lebesgue measure by $m$ and choose $E\subseteq A^c$ with $0<m(E)<\infty$.
    For each $n\geq 1$ set $\nu_n:=(s^n)_*\nu$. By Fubini,
    \[
        \frac{1}{m(E)}\int_E \nu_n(E-z)\dd m(z)
        =\int_B \frac{m(E\cap(E-v))}{m(E)}\dd\nu_n(v).
    \]
    The right-hand side tends to $1$ as $n\to\infty$. Indeed,
    $\nu_n$ converges weakly to $\delta_0$ by contractivity,
    and continuity of translations in $L^1(B,m)$ gives
    $m(E\cap(E-v))\to m(E)$ as $v\to 0$. We can therefore choose
    $z_n\in E$ with $\nu_n(E-z_n)\to 1$. If $g_n$ is $s^n$ followed
    by translation by $z_n$, then $\nu(g_n^{-1}E)\to 1$, and hence
    $\nu(g_n^{-1}A)\to 0$.

    A concrete example for such an action is the affine action of $\R^* \ltimes \R^d$ on $B=\R^d$, where $\R^*$ acts by scalar multiplication. Thus, the affine action of the subgroup $\R^* \ltimes \R^d$ on $\R^d$ is SAT.
\end{Ex}

\begin{Ex}\label{Ex:Nil_is_SAT}\em
The previous example extends almost verbatim to nilpotent groups.
Let $U$ be a connected and simply connected nilpotent group,
and let $B=U$, endowed with the Haar measure class.
Let $G<\Aut(U)\ltimes U$ be a group, containing $U$ and a contracting element $s\in \Aut(U)$, that is, the differential of $s$ contracts the Lie algebra of $U$.
The exponential map gives $s^n(u)\to e$ as $n\to\infty$ for every $u\in U$. The same
averaging argument applies with Haar measure on $U$ and $Ev^{-1}$
in place of $E-v$. Thus the action of $G$ on $B$ is SAT.
\end{Ex}

\begin{Ex}\label{Ex:U_is_SAT}\em
    Let $G$ be any noncompact connected semisimple Lie group with finite center and no nontrivial compact factor and let $Q<G$ be a parabolic subgroup.
    Let $U\lhd Q$ be its unipotent radical $U$ and choose a Levi subgroup $L<Q$, so that $Q=L\ltimes U$.
    Identify the action of $Q$ on $Q/L$ with the affine action of $Q$ on $U$ and let $B=U$, endowed with the Haar-measure class.
    The split part of the center of the adjoint Levi contains a
    one-parameter subgroup whose positive-time elements contract the
    image of $U$, see e.g.~\cite[Lemma II.3.1]{Margulis91}. This subgroup lifts to a
    one-parameter subgroup of $L$ whose commutators with $L$ take
    values in the finite center of $G$. By continuity these commutators
    are trivial, so the lift lies in $Z(L)$. Since the adjoint quotient
    is an isomorphism on $U$, a positive-time element of the lift
    contracts $U$ as well. By the
    previous example the $Z(L)\ltimes U$ action on $B$ is SAT. In
    particular, the $Q$ action on $B$ is SAT.
\end{Ex}

\begin{Ex}\label{Ex:Poisson_is_SAT}\em
    Jaworski showed in \cite{Jaworski94} that the Furstenberg--Poisson boundary of a random walk on a countable discrete group is SAT, and subsequently generalized this result to spread out random walks on arbitrary lcsc groups in \cite{Jaworski95}.
\end{Ex}

\subsection{Proof of Theorem~\ref{Tm:SAT}}

We prove a somewhat stronger result, from which Theorem~\ref{Tm:SAT} follows.
\begin{Tm}\label{Tm:SAT_order_isomorphism}
    Let $B$ be a SAT $G$-space, let $\nu$ be a probability measure
    representing its measure class, and let $M$ be a $G$-von Neumann algebra.
    Denote by $\CP_G^{\mathrm n}(M,L^\infty(B))$ the cone of normal
    $G$-equivariant completely positive maps, ordered by complete positivity.
    Then the map
    \[
        \CP_G^{\mathrm n}(M,L^\infty(B))\to M_*^+,
        \quad
        \Phi\mapsto \nu\circ\Phi,
    \]
    is an order isomorphism onto its image. Equivalently, for every
    $\Phi,\Psi\in\CP_G^{\mathrm n}(M,L^\infty(B))$,
    \[
        \Phi\leq\Psi
        \quad\iff\quad
        \nu\circ\Phi\leq\nu\circ\Psi.
    \]
\end{Tm}

\begin{proof}
    One implication is immediate. Suppose conversely that
    $\nu\circ\Phi\leq\nu\circ\Psi$, and set $\Theta:=\Psi-\Phi$.
    We will show that $\Theta$ is completely positive.

    Fix $n\in\N$ and $a=[a_{ij}]\in\M_n(M)_+$. Set
    $F:=\Theta_n(a)\in\M_n(L^\infty(B))$, and fix
    $\xi=(\xi_1,\ldots,\xi_n)\in\C^n$. Then
    \[
        f_\xi
        :=
        \langle \xi,F\xi\rangle
        =
        \Theta\left(
            \sum_{i,j=1}^n\overline{\xi_i}a_{ij}\xi_j
        \right)
        \in L^\infty(B).
    \]
    Since $a\geq0$, the element
    $a_\xi:=\sum_{i,j=1}^n\overline{\xi_i}a_{ij}\xi_j$ is positive
    in $M$. Hence, for every $g\in G$,
    \[
        \int_B f_\xi\,\dd(g\nu)
        =
        (\nu\circ\Theta)(g^{-1}a_\xi)
        \geq0.
    \]

    We claim that SATness implies that $f_\xi\geq0$ almost everywhere. Otherwise, there
    are $\epsilon>0$ and a measurable set $E\subseteq B$ of positive
    measure such that $f_\xi\leq-\epsilon$ on $E$. Choose $M>0$ such
    that $f_\xi\leq M$ almost everywhere. Then for every $g\in G$,
    \[
        0
        \leq
        \int_B f_\xi\,\dd(g\nu)
        \leq
        -\epsilon\,g\nu(E)+M\left(1-g\nu(E)\right),
    \]
    and therefore, for all $g\in G$,
    \[
        g\nu(E)\leq\frac{M}{M+\epsilon}<1.
    \]
    On the other hand, since $\nu(E)>0$ and $B$ is SAT,
    $\sup_{g\in G}g\nu(E)=1$, a contradiction. Thus
    $f_\xi\geq0$ almost everywhere.

    Applying this to every $\xi$ in a countable dense subset of
    $\C^n$, and intersecting the corresponding conull sets, we obtain
    that $F(b)\geq0$ for almost every $b\in B$. Hence
    $\Theta_n(a)\geq0$.

    Since this holds for every $n\in\N$ and every
    $a\in\M_n(M)_+$, the map $\Theta=\Psi-\Phi$ is completely
    positive. Thus $\Phi\leq\Psi$.
\end{proof}

\begin{proof}[Proof of Theorem~\ref{Tm:SAT}]
    By Theorem~\ref{Tm:SAT_order_isomorphism}, the map
    $\pi_\nu:\S_B(M)\to \S_\nu(M)$ is injective. It is surjective by
    the definition of $\S_\nu(M)$, and hence is an affine isomorphism.
\end{proof}

\subsection{Uniqueness of $B$-states}

We now prove uniqueness of $B$-states on ergodic von Neumann algebras.

\begin{Tm}\label{Tm:unique_B_state}
    Let $G$ be a locally compact second countable group, let $B$ be a
    SAT $G$-space, and let $M$ be an ergodic $G$-von Neumann algebra.
    Then there exists at most one normal $G$-equivariant UCP map $M\to L^\infty(B)$.
\end{Tm}

\begin{proof}
    Fix a probability measure $\nu$ representing the measure class of
    $B$, and let
    $\Phi_1,\Phi_2:M\to L^\infty(B)$ be normal $G$-equivariant UCP
    maps. Set $\phi_i:=\nu\circ\Phi_i$ for $i=1,2$, and let
    $\eta:=\phi_1-\phi_2$. We will show that $\eta=0$.

    Suppose, toward a contradiction, that $\eta\neq0$, and let
    $\eta=\eta_+-\eta_-$ be its Jordan decomposition, namely the unique such decomposition for which $\eta_+,\eta_-\in M_*^+$ have orthogonal support projections; see e.g. \cite[II.6.3.4]{Blackadar}. Since
    $\eta(1)=0$, there is a number $c>0$ such that
    $\eta_+(1)=\eta_-(1)=c$. Let $p\in M$ be the support projection
    of $\eta_+$. Since the support projections of $\eta_+$ and
    $\eta_-$ are orthogonal, we have $\eta(p)=c$.

    Set $F:=\Phi_1(p)-\Phi_2(p)\in L^\infty(B)_{\rm sa}$. By the
    equivariance of $\Phi_1$ and $\Phi_2$,
    \[
        (g\nu)(F)=\eta(g^{-1}p)=(g\eta)(p)\leq c
    \]
    for every $g\in G$.

    We claim that $F\leq c1$. Otherwise, there exist $\epsilon>0$
    and a measurable set $E\subseteq B$ of positive measure such that
    $F\geq c+\epsilon$ on $E$. Since $B$ is SAT, there is a
    sequence $(g_n)$ in $G$ such that $(g_n\nu)(E)\to1$ as $n\to\infty$.
    Therefore, for all $n\geq 1$,
    \[
        (g_n\nu)(F)
        \geq
        (c+\epsilon)(g_n\nu)(E)
        -\|F\|\left(1-(g_n\nu)(E)\right).
    \]
    The lower bound tends to $c+\epsilon$ as $n\to\infty$,
    contradicting $(g_n\nu)(F)\leq c$ for all $n\geq 1$. Thus $F\leq c1$.

    On the other hand, $\nu(F)=\eta(p)=c$. Since $\nu$ is faithful on
    $L^\infty(B)$, it follows that $F=c1$. Thus, $\eta(gp)=\nu\left(\Phi_1(gp)-\Phi_2(gp)\right)=\nu(gF)=c$ for all $g\in G$.
    
    Fix $g\in G$. Since the Jordan
    decomposition of $g\eta$ is $g\eta_+-g\eta_-$, we have
    $(g\eta)(p)\leq(g\eta_+)(1)=c$. Thus $c=\eta(gp)\leq\eta_+(gp)\leq\eta_+(1)=c$,
    so we have $\eta_+(1-gp)=0$. By the definition of the support
    projection $p$ of $\eta_+$, this implies that $p\leq gp$. Applying
    the same conclusion to $g^{-1}$ gives $gp\leq p$. Hence $gp=p$
    for every $g\in G$, so $p\in M^G$.

    Since $M$ is ergodic and $p\neq0$, we must have $p=1$. But the
    support projection of $\eta_-$ is orthogonal to $p$, and therefore
    $\eta_-=0$. This contradicts
    $\eta_-(1)=c>0$. We conclude that $\eta=0$, namely, $\nu\circ\Phi_1=\nu\circ\Phi_2$.
    Finally, Theorem~\ref{Tm:SAT_order_isomorphism} implies that
    $\Phi_1=\Phi_2$.
\end{proof}

\begin{Rk}\em
    In forthcoming work of the authors, we extend the notion of ergodicity
    to $B$-states on $G$-C*-algebras and show that, when $B$ is SAT,
    a $B$-state is ergodic if and only if it is an extreme point of the
    convex set of all $B$-states.
\end{Rk}

\section{A noncommutative Nevo--Zimmer factor theorem}\label{Sec:Nevo-Zimmer}

In this section, we use the results of \S\ref{Sec:Satic} in order to prove Theorem~\ref{Tm:NZ} from the introduction and its generalization, Theorem~\ref{Tm:ncNZ} below.

\subsection{Ergodic states and ergodic UCP maps}\label{Sec:Ergodic_UCP_maps}

For a faithful normal state $\phi$ on a $G$-von Neumann algebra $M$, we say that
$\phi$ is \emph{ergodic} if $M^G=\C1_M$.

We now extend this terminology to invariant UCP maps. In this setting,
the fixed-point algebra need not be trivial.

\begin{Dn}\label{Dn:ergodic_UCP}
    Let $M$ be a $G$-von Neumann algebra, let $R$ be a von Neumann
    algebra, and let $\Phi:M\to R$ be a normal, faithful, invariant UCP
    map. We say that $\Phi$ is {\em $G$-ergodic}, or simply
    {\em ergodic}, if $\Phi|_{M^G}:M^G\to R$ is a normal $*$-isomorphism.
\end{Dn}

Thus, when $R=\C$, this is precisely the usual notion of ergodicity.
More generally, identifying $M^G$ with $R$ through $\Phi|_{M^G}$, the
map $\Phi$ becomes a faithful normal conditional expectation $M\to M^G$.

For semisimple groups, we say that an ergodic UCP map
$\Phi:M\to R$ is {\em irreducibly ergodic} if it is $S$-ergodic
for every simple factor $S$ of $G$.
Equivalently, writing $F=M^G$, an ergodic $\Phi$ is irreducibly ergodic if $M^S=F$ for every simple factor $S$ of $G$.

\begin{La}\label{La:scalarization}
    Let $G$ be an lcsc group, let $M$ be a $G$-von Neumann algebra, and let
    $\Phi:M\to\B(H)$ be a normal, faithful, invariant, ergodic UCP map.
    Set $F:=M^G$.

    For a unit vector $\xi\in H$, let $e_\xi\in\B(H)$ be the
    orthogonal projection onto $\C\xi$, and set
    $q_\xi:=(\Phi|_F)^{-1}(e_\xi)\in F$. Then $q_\xi$ is the support
    projection of the normal state $\Phi_\xi$ on $M$, given by
    $\Phi_\xi(x):=\langle\xi,\Phi(x)\xi\rangle$ for all $x\in M$. Moreover,
    $\Phi_\xi|_{q_\xi Mq_\xi}$ is a faithful, normal, invariant
    ergodic state.

    If, in addition, $G$ is semisimple and $\Phi$ is irreducibly
    ergodic, then $\Phi_\xi|_{q_\xi Mq_\xi}$ is irreducibly ergodic.
\end{La}

\begin{proof}
    Since $\Phi|_F$ is a $*$-isomorphism, $F$ is contained in the
    multiplicative domain of $\Phi$. Writing $q=q_\xi$ and $e=e_\xi$,
    we therefore have $\Phi(qxq)=e\Phi(x)e$ for every $x\in M$.
    Since $e\xi=\xi$, it follows that
    $\Phi_\xi(x)=\Phi_\xi(qxq)$ for every $x\in M$. Thus the support
    projection of $\Phi_\xi$ is dominated by $q$.

    Let $x\in qMq$ be positive and suppose that $\Phi_\xi(x)=0$.
    Since $\Phi(x)=e\Phi(x)e\in e\B(H)e=\C e$, we obtain
    $\Phi(x)=0$. Faithfulness of $\Phi$ gives $x=0$. Hence
    $\Phi_\xi$ is faithful on $qMq$, and its support projection is
    exactly $q$.

    Since $\Phi|_F$ is a $*$-isomorphism and $\Phi(q)=e$, we have
    $qFq=\C q$. As $q\in M^G$, the corner $qMq$ is $G$-invariant and
    \[
        (qMq)^G=qM^Gq=qFq=\C q.
    \]
    Thus $\Phi_\xi|_{qMq}$ is ergodic.

    Finally, if $G$ is semisimple and $\Phi$ is irreducibly ergodic,
    then $M^S=F$ for every simple factor $S$ of $G$. Hence
    $(qMq)^S=qM^Sq=qFq=\C q$, proving irreducible ergodicity.
\end{proof}

\begin{Rk}\em
    Our notion of ergodicity agrees with that of Kennedy and
    Shamovich~\cite{KennedyShamovich22} for faithful normal invariant
    UCP maps $\Phi:M\to\B(H)$, when $G$ is a countable discrete group.
    Indeed, let $(\pi,V,K)$ be the minimal covariant Stinespring
    representation of $\Phi$, with $U$ the implementing unitary
    representation. By \cite[Proposition~13.2]{KennedyShamovich22},
    $\Phi$ is ergodic in their sense if and only if
    $\Phi(M)'=\C1_H$ and $VH=K^G$.

    Let $P$ be the orthogonal projection onto $K^G$. By the mean
    ergodic theorem (see the proof of
    \cite[Lemma~12.6]{KennedyShamovich22}), $P$ belongs to the strong
    operator closure of the convex hull of $\{U_g:g\in G\}$.
    Since $\pi(gx)V=U_g\pi(x)V$ for every $g\in G$ and $x\in M$,
    there is a net $(x_i)$ of convex combinations of elements of
    $Gx$ such that $\pi(x_i)V\to P\pi(x)V$ strongly.
    Let $y$ be an ultraweak cluster point of $(x_i)$.
    By normality of $\pi$, we have $\pi(y)V=P\pi(x)V$. for every $g\in G$,
    Since $\pi(gy)V=U_g\pi(y)V=\pi(y)V$ for every $g\in G$, we have $\Phi((gy-y)^*(gy-y))=0$. By faithfulness of $\Phi$, it follows that $y\in M^G$.
    Moreover, by the $G$-invariance of $\Phi$, we have $\Phi(x_i)=\Phi(x)$ for every $i$, so that $\Phi(y)=\Phi(x)$. Thus, $\Phi(M)=\Phi(M^G)$ and
    by minimality of the Stinespring representation, $K^G=\overline{\span\left(\pi(M^G)VH\right)}$.

    The latter equality shows that $VH=K^G$ if and only if $VH$
    reduces $\pi(M^G)$, or equivalently, $\Phi|_{M^G}$ is a
    $*$-homomorphism. In this case, by the former equality and
    the bicommutant theorem, $\Phi(M)'=\C1_H$ if and only if
    $\Phi(M^G)=\B(H)$. The desired equivalence now follows
    from the faithfulness and normality of $\Phi$.
\end{Rk}

\subsection{A Noncommutative Nevo--Zimmer Theorem}

Henceforth, let $G$ be a connected semisimple Lie group with finite
center and no compact factors, and assume that
$G$ has real rank at least two. Fix a minimal parabolic subgroup
$P\leq G$.
Fix a probability measure $\nu_P$ representing the $G$-invariant
measure class on $G/P$. For every parabolic subgroup $Q$ containing
$P$, let $\nu_Q$ be the pushforward of $\nu_P$ to $G/Q$.

Let $M$ be a $G$-von Neumann algebra and let $N\subseteq L^\infty(G/P)\botimes M$ be a $G$-invariant von Neumann subalgebra. We will write
\[
    \BB(N):=
    N\cap
    \left(
        L^\infty(G/P)\botimes\C1_M
    \right).
\]
This is a $G$-invariant abelian von Neumann subalgebra of $N$.

This notation agrees with the boundary algebra introduced above in the
scalar case. Indeed, if $\rho$ is a faithful normal state on $M$, then
\[
    \Theta_\rho:=
    (\id\otimes\rho)|_N:
    N\to L^\infty(G/P)
\]
is the restriction of a faithful normal conditional expectation. Its
multiplicative domain is therefore exactly
$N\cap \left(L^\infty(G/P)\botimes\C1_M \right) = \BB(N)$.

\begin{La}\label{La:boundary_corner}
    Let $F\subseteq M$ be a unital factor, and let
    $N\subseteq L^\infty(G/P)\botimes M$ be a von Neumann subalgebra
    such that $1_{L^\infty(G/P)}\otimes F\subseteq N$.
    Let $q\in F$ be a nonzero projection and set $N_q:=(1\otimes q)N(1\otimes q)
        \subseteq L^\infty(G/P)\botimes qMq$.
    Then $\BB(N_q)=\BB(N)(1\otimes q)$ where $\BB(N_q):=
        N_q\cap
        \left(L^\infty(G/P)\botimes\C q\right)$.
\end{La}

\begin{proof}
    If $f\otimes1_M\in\BB(N)$, then $f\otimes q = (1\otimes q)(f\otimes1_M)(1\otimes q) \in\BB(N_q)$,
    and hence $\BB(N)(1\otimes q)\subseteq\BB(N_q)$.

    Conversely, suppose that $f\otimes q\in\BB(N_q)$. In particular,
    $f\otimes q\in N$. Since $1\otimes F\subseteq N$, for every
    $a,b\in F$ we have
    \[
        f\otimes aqb
        =
        (1\otimes a)(f\otimes q)(1\otimes b)
        \in N.
    \]
    Since $F$ is a factor and $q\neq0$, the ultraweakly closed
    two-sided ideal of $F$ generated by $q$ is all of $F$. Thus
    $\span(FqF)$ is ultraweakly dense in $F$.
    Since $N$ is ultraweakly closed, it follows that $f\otimes 1_M\in N$.
    Hence $f\otimes1_M\in\BB(N)$, and therefore $f\otimes q\in\BB(N)(1\otimes q)$.
\end{proof}

We can now state the general form of our noncommutative Nevo--Zimmer
theorem.

\begin{Tm}[Noncommutative Nevo--Zimmer Theorem]\label{Tm:ncNZ}
    Let $M$ be a $G$-von Neumann algebra and let $\varphi:M\to\B(H)$ be a normal, faithful, invariant, irreducibly ergodic UCP map. Set $F:=M^G$. Let $N\subseteq L^\infty(G/P)\botimes M$ be a $G$-invariant von Neumann subalgebra such that $1_{L^\infty(G/P)}\otimes F\subseteq N$, and set $\psi:=(\nu_P\otimes\varphi)|_N$.

    Then there is a parabolic subgroup $P\leq Q\leq G$ such that
    \[
        \BB(N)=L^\infty(G/Q)\botimes\C1_M.
    \]
    Moreover, for every unit vector $\xi\in H$, there exists a normal
    $G$-equivariant conditional expectation
    $E_\xi:N\to\BB(N)$ such that
    \[
        \langle\xi,\psi(E_\xi(x))\xi\rangle
        =
        \langle\xi,\psi(x)\xi\rangle
    \]
    for every $x\in N$. Finally, $Q=G$ if and only if $\psi$ is $G$-invariant.
\end{Tm}
Notice that when $H=\C$, we have $F=\C1_M$, so the additional assumption $1\otimes F\subseteq N$ is automatic.

    \begin{Rk}\em
        Note that, in particular, if $\psi$ is not $G$-invariant, then $N$ contains a
    nontrivial $G$-invariant abelian von Neumann subalgebra of the form
    $L^\infty(G/Q)$ for some proper parabolic subgroup
    $P\leq Q<G$.
    \end{Rk}

The following proposition reduces the theorem to the case of states.

\begin{Pn}\label{Pn:StatesAreEnough}
    If Theorem~\ref{Tm:ncNZ} holds when $H$ is one-dimensional, then it
    holds for arbitrary Hilbert spaces.
\end{Pn}

\begin{proof}
    Assume that Theorem~\ref{Tm:ncNZ} holds when $H$ is one-dimensional.
    Let $\varphi:M\to\B(H)$ and
    $N\subseteq L^\infty(G/P)\botimes M$ be as in the theorem, and set
    $F:=M^G$. Fix a unit vector $\xi\in H$. Let $e_\xi\in\B(H)$ be the
    projection onto $\C\xi$, set
    $q_\xi:=(\varphi|_F)^{-1}(e_\xi)$, and define
    \[
        N_\xi
        :=
        (1\otimes q_\xi)N(1\otimes q_\xi)
        \subseteq
        L^\infty(G/P)\botimes q_\xi Mq_\xi.
    \]
    Since $1\otimes F\subseteq N$, the projection $1\otimes q_\xi$ belongs to $N$. Moreover, since $q_\xi\in M^G$, the corner $N_\xi$ is $G$-invariant.

    Define $\varphi_\xi(x):=\langle\xi,\varphi(x)\xi\rangle$, for all $x\in M$.
    By Lemma~\ref{La:scalarization}, the restriction of $\varphi_\xi$
    to $q_\xi Mq_\xi$ is a faithful normal invariant irreducibly
    ergodic state. We may therefore apply the scalar case of
    Theorem~\ref{Tm:ncNZ} to $N_\xi$. Thus there is a parabolic subgroup
    $P\leq Q_\xi\leq G$ such that $\BB(N_\xi)=L^\infty(G/Q_\xi)\botimes\C q_\xi$.
    By Lemma~\ref{La:boundary_corner}, $\BB(N_\xi)=\BB(N)(1\otimes q_\xi)$.
    Since $f\otimes1_M\mapsto f\otimes q_\xi$ is an injective $*$-isomorphism from $\BB(N)$ onto
    $\BB(N)(1\otimes q_\xi)$, it follows that $\BB(N)= L^\infty(G/Q_\xi)\botimes\C1_M$.
    In particular, this algebra, and hence the corresponding factor
    $G/Q_\xi$, is independent of $\xi$. We denote the resulting
    parabolic subgroup by $Q$.

    Let $\widetilde E_\xi: N_\xi\to\BB(N_\xi)$ be the normal $G$-equivariant conditional expectation supplied by the scalar theorem. Let
    $\theta_\xi:\BB(N)\to\BB(N_\xi)$ be defined by
    $\theta_\xi(f\otimes1_M):=f\otimes q_\xi$ for all $f\otimes1_M\in\BB(N)$.
    Then $\theta_\xi$ is a normal $G$-equivariant $*$-isomorphism.
    Define
    \[
        E_\xi(x)
        :=
        \theta_\xi^{-1}
        \left(
            \widetilde E_\xi
            \left((1\otimes q_\xi)x(1\otimes q_\xi)\right)
        \right)
        \quad \text{for every } x\in N.
    \]
    The map $E_\xi:N\to\BB(N)$ is normal, $G$-equivariant and UCP,
    and it restricts to the identity on $\BB(N)$. Hence it is a
    conditional expectation.

    Set $\psi_\xi(x):= \langle\xi,\psi(x)\xi\rangle=(\nu_P\otimes\varphi_\xi)(x)$ for all $x \in N$.
    Since $q_\xi$ is the support projection of $\varphi_\xi$, we have
    $\psi_\xi(x)=\psi_\xi\left((1\otimes q_\xi)x(1\otimes q_\xi)\right)$
    for all $x\in N$.
    Moreover, for every $y\in\BB(N)$, we have $\psi_\xi(y)=\psi_\xi(\theta_\xi(y))$.
    Since $\widetilde E_\xi$ preserves the scalar state
    $(\nu_P\otimes\varphi_\xi)|_{N_\xi}$, it follows that, for all $x\in N$,
    $\psi_\xi(E_\xi(x))=\psi_\xi(x)$ or equivalently
    $\langle\xi,\psi(E_\xi(x))\xi\rangle
        =
        \langle\xi,\psi(x)\xi\rangle$.

    It remains to prove the assertion concerning invariance. If $Q<G$,
    then the restriction of $\psi$ to $\BB(N)=L^\infty(G/Q)\botimes\C1_M$
    is given by $\psi(f\otimes1_M)=\nu_Q(f)I_H$ for all $f\in L^\infty(G/Q)$.
    Since $\nu_Q$ fails to be $G$-invariant, so does $\psi$.

    Conversely, suppose that $Q=G$, so that $\BB(N)=\C1$. For every
    unit vector $\xi\in H$, the conditional expectation $E_\xi$ is
    $G$-equivariant and $\psi_\xi\circ E_\xi=\psi_\xi$. Since $G$ acts
    trivially on $\C1$, it follows that $\psi_\xi$ is $G$-invariant.
    Thus, for every $g\in G$, every self-adjoint $x\in N$, and every
    unit vector $\xi\in H$,
    \[
        \langle\xi,(\psi(gx)-\psi(x))\xi\rangle=0.
    \]
    For every $g\in G$, this gives $\psi(gx)=\psi(x)$ for all
    self-adjoint $x\in N$, and hence for all $x\in N$. Thus $\psi$
    is $G$-invariant.
\end{proof}


\subsection{Preparation}

We begin with the following lemma which is the core of our proof. The lemma is phrased for a general locally compact second countable group, but we will use it for Lie groups. More precisely, let $P$ be a minimal parabolic subgroup in a higher-rank semisimple connected Lie group with finite center and no compact factors, and let $P_0$ be its opposite parabolic subgroup. Let $Q\geq P$ be a maximal parabolic subgroup with $U$ its unipotent radical, and $L$ its Levi part (i.e. reductive part). 
The lemma will be applied for the case where 
$Z_1=L/P_0$, $Z_2=U$, and $H=SU$, where $S$ is the center of $L$.


\begin{La}\label{La:DecomposeToSAT}
    Let $H$ be a locally compact second countable group. Let
    $(Z_1,\nu_1)$ be an $H$-trivial probability space and let
    $(Z_2,\nu_2)$ be an $H$-SAT probability space. Let $N$ be an
    ergodic $H$-von Neumann algebra and let $\Phi:N\to L^\infty(Z_1)\botimes L^\infty(Z_2)$
    be a normal $H$-equivariant UCP map.

    Set $\rho:=(\nu_1\otimes\id)\circ\Phi:
     N\to L^\infty(Z_2)$.
    Then $\Phi(x)=1\otimes\rho(x)$ for all $x \in N$.
    In particular, $\Phi(N)\subseteq 1\otimes L^\infty(Z_2)$.
\end{La}

\begin{proof}
    For every measurable $A\subseteq Z_1$ let $\omega_A$ be the normal
    linear functional given by $\omega_A(f):=\nu_1(1_A f)$ for all
    $f\in L^\infty(Z_1)$. If $\nu_1(A)\in(0,1)$ we also denote by
    $\nu_A:=\frac{1}{\nu_1(A)}\omega_A$ the corresponding normal state.
    For such $A$ define $\rho_A:=(\nu_A\otimes\id_{L^\infty(Z_2)})\circ\Phi$.
    Since the $H$-action on $Z_1$ is trivial, $\rho_A$ is a normal
    $H$-equivariant UCP map from $N$ into $L^\infty(Z_2)$.
    Since $N$ is ergodic and $Z_2$ is an $H$-SAT space,
    Theorem~\ref{Tm:unique_B_state} implies that $\rho_A=\rho$ for every such $A$.

    Now let $x\in N$. Then, for every measurable $A\subseteq Z_1$,
    \[
    (\omega_A\otimes\id_{L^\infty(Z_2)}) \left(\Phi(x)-1\otimes\rho(x)\right)=0.
    \]
    Indeed, for $0<\nu_1(A)<1$, the left-hand side is
    $\nu_1(A)\rho_A(x)-\nu_1(A)\rho(x)$; the cases $\nu_1(A)=0$ and
    $\nu_1(A)=1$ follow directly from the definition of $\rho$.
    Since the linear span of the characteristic functions is norm dense in $L^1(Z_1)\cong L^\infty(Z_1)_*$, we have
    $(\omega\otimes\id_{L^\infty(Z_2)}) \left(\Phi(x)-1\otimes\rho(x)\right)=0$,
    for every $\omega \in L^\infty(Z_1)_*$. Thus, for all $\omega \in L^\infty(Z_1)_*$ and $\sigma \in L^\infty(Z_2)_*$ we have
    \[
    (\omega \otimes \sigma)\left(\Phi(x)-1\otimes\rho(x)\right)=0.
    \]
    Since the linear span of $\omega \otimes \sigma$, for $\omega \in L^\infty(Z_1)_*$ and $\sigma \in L^\infty(Z_2)_*$, is dense in $(L^\infty(Z_1) \botimes L^\infty(Z_2))_*$, we have that
    $\Phi(x)-1\otimes\rho(x)=0$.
\end{proof}

Now let $Q$ be a topological group that is a semidirect product of the form $L \ltimes U$; the letters $Q$, $L$, and $U$ were not accidentally chosen and will soon make sense. Then, since $L$ is isomorphic to $Q/U$, it admits a natural transitive $Q$-action. This action extends the left action of $L$ itself. Also, if $K$ is any subgroup of $L$, this $Q$-action naturally induces a $Q$-action on $L/K$. Since $U$ acts trivially on $L$, and since $U$ is normal, it acts trivially on the cosets $L/K$ as well.

The normal subgroup $U$ is, of course, a $U$-space with its usual left action. Since it is normal, $L$ acts on it by conjugation, that is $l \cdot u := l u l^{-1}$ for every $l\in L$ and $u \in U$. These left $U$-action and {\em twisted} $L$-action give $U$ a structure of a $Q$-space. We claim that as $Q$-spaces $Q/K$ and the product space $L/K \times U$ are the same.

\begin{La}\label{La:TopologicalDecomposition}
    Let $Q$ be a topological group, which is a semidirect product of the form $L \ltimes U$, and let $K \leq L$. Then with the $Q$-actions on $L/K$ and $U$ described above,
    \[
       Q/K \cong L/K \times U
    \]
    $Q$-equivariantly.
\end{La}
\begin{proof}
    Let $\varphi :  L/K \times U \to Q/K$ be defined by
    \[
       \varphi(lK,u)=ulK \quad \text{for all $lK \in L/K$ and $u \in U$}. 
    \]
    The map $\varphi$ is easily seen to be a well-defined continuous bijection with a continuous inverse. It remains to show it is equivariant. We will check this separately on $U$ and $L$. Indeed, 
    \[
    \varphi(\tilde{u}(lK,u))		= 		\varphi(lK,\tilde{u}u)
											= 		\tilde{u}ulK
											= 		\tilde{u}\varphi(lK,u),
    \]
    and
    \[
    \varphi(\tilde{l}(lK,u))		= 		\varphi(\tilde{l}lK,\tilde{l}u\tilde{l}^{-1})
											= 		\tilde{l}ulK
											= 		\tilde{l}\varphi(lK,u)
    \]
    for every $u,\tilde{u} \in U$ and $l,\tilde{l} \in L$.
\end{proof}

We will now apply this in a very specific case. 

Henceforth, $G$ will always denote a higher-rank semisimple connected Lie group with finite center and no compact factors. Fix $P \leq G$ as a minimal parabolic subgroup and let $P_0$ stand for its opposite parabolic subgroup. Let $P  \leq Q \lneq G$ be any parabolic subgroup of $G$. Since $G$ is higher-rank, whenever $Q$ is maximal, the first containment $P \leq Q$ is also strict. Let $U$ be its unipotent radical and let $Q_0$ be the opposite parabolic subgroup containing $P_0$. We choose the Levi part (i.e. reductive part) $L:=Q\cap Q_0$, so that $Q=L\ltimes U$.
Since $P_0\leq Q_0$, we have $K:=L\cap P_0=Q\cap P_0$. Then Lemma~\ref{La:TopologicalDecomposition} gives a
$Q$-equivariant identification $Q/K\cong L/K\times U$.
Let $\nu$ be a probability measure representing the unique
$G$-invariant measure class on $G/P_0$, and denote by $U_P$ the
unipotent radical of $P$. By
\cite[Lemma~IV.2.2 and \S IV.2.6]{Margulis91},
$U_PP_0/P_0$ is conull in $G/P_0$.
Since $U_P\leq P\leq Q$, it follows that
$QP_0/P_0$ is also conull in $G/P_0$. Since $QP_0/P_0\cong Q/(Q\cap P_0)=Q/K$,
we therefore obtain, modulo null sets, a $Q$-equivariant
identification $G/P_0\cong L/K\times U$.

For a subgroup $X \leq G$ we denote by $X/P_0$ the image of $X$ under the quotient map by $P_0$. Thus, in this language, modulo null sets, we obtain the $Q$-equivariant
identification 
\[
G/P_0\cong Q/P_0  \cong L/P_0\times U
\]

Choose probability measures $\nu_1$ and $\nu_2$ on $L/P_0$ and $U$,
respectively, such that $\nu_1\otimes\nu_2$ represents the measure
class induced by $\nu$ under this identification. Then $\nu_2$ lies
in the Haar measure class of $U$.
Let $S$ be the center of $L$. By Example \ref{Ex:U_is_SAT}, $(U,\nu_2)$ is an $SU$-SAT space. 

We sum up the properties of the above decomposition in the following lemma.

\begin{La}\label{La:TheDecomposition}
Fix $P \leq G$ as a minimal parabolic subgroup with an opposite parabolic subgroup $P_0$. Let $P  \leq Q \lneq G$ be any parabolic subgroup of $G$ and let $Q_0$ be its opposite containing $P_0$. Write $Q=L\ltimes U$ with $L=Q\cap Q_0$ and set $S:=Z(L)$.
Then with the natural actions described above we have, modulo null sets,
\[
G/P_0 \cong Q/P_0 \cong L/P_0 \times U.
\]
In addition, $SU$ acts SAT-ly on $U$ and trivially on $L/P_0$, and $L$ acts transitively on $L/P_0$ and fixes the point $e$ in $U$.
\end{La}

\begin{Pn}\label{Pn:isom_of_prod}
    Let $Y$ be an $S\ltimes U$-space on which $U$ acts trivially, and
    let $S\ltimes U$ act on $Y\times U$ by the product of the action on
    $Y$ and the affine action on $U$. Then, for every $S\ltimes U$-von
    Neumann algebra $N$,
    \[
        \left(L^\infty(Y\times U)\botimes N\right)^U
        \cong L^\infty(Y)\botimes N
    \]
    $S$-equivariantly and normally. Moreover, the isomorphism may be
    chosen to fix $L^\infty(Y)\botimes\C1_N$ pointwise.
\end{Pn}

\begin{proof}
    Identify
    $L^\infty(Y\times U)\botimes N$ with $L^\infty(Y\times U,N)$ and
    define a normal $*$-automorphism $\Theta$ by
    $(\Theta F)(y,u):=u^{-1}(F(y,u))$ for every
    $F\in L^\infty(Y\times U,N)$ and almost every $(y,u)\in Y\times U$.

    A direct calculation shows that $\Theta$ intertwines the diagonal
    $U$-action with the action of $U$ by left translation on the
    $U$-coordinate alone. Hence it induces an isomorphism
    \[
        \left(L^\infty(Y\times U)\botimes N\right)^U
        \cong L^\infty(Y)\botimes N.
    \]
    The same formula shows that $\Theta$ is $S$-equivariant. Finally,
    $\Theta(f\otimes1_N)=f\otimes1_N$ for every $f\in L^\infty(Y)$.
\end{proof}

\begin{La}\label{La:ncHM}
	Let $G$ be a connected semisimple Lie group with finite center and no compact factors. Let $M$ be a $G$-von Neumann algebra with a faithful normal invariant irreducibly ergodic state $\varphi$. Let $S$ be a subgroup of $G$ with a noncompact closure. Then $M^S$ is trivial.
\end{La}

\begin{proof}
	For $x\in M^S$, set $y:=x-\varphi(x)1$. Then $y$ is $S$-invariant
	and $\varphi(y)=0$. Let $(H_\varphi,\pi_\varphi,\xi_\varphi)$ be
	the GNS representation of $\varphi$. Since $\varphi$ is faithful
	and invariant, $G$ acts unitarily on $H_\varphi$ by
	$g\pi_\varphi(z)\xi_\varphi=\pi_\varphi(gz)\xi_\varphi$ for all
	$z\in M$ and $g\in G$.

	By irreducible ergodicity, $M^{G_i}=\C1$ for every simple factor
	$G_i$ of $G$. Let $P_i$ be the projection onto the $G_i$-invariant
	vectors. Since $\xi_\varphi$ is invariant and separating, the
	Kov\'acs--Sz\H{u}cs theorem~\cite{KovacsSzucs66} gives a normal
	conditional expectation $E_i:M\to M^{G_i}$ with
	$P_i\pi_\varphi(z)\xi_\varphi=\pi_\varphi(E_i(z))\xi_\varphi$ for all
	$z\in M$.
	By cyclicity, the $G_i$-invariant vectors are therefore precisely
	$\C\xi_\varphi$. Thus $H_\varphi\ominus\C\xi_\varphi$ has no
	nonzero invariant vectors under any simple factor of $G$. By the
	product form of the Howe--Moore theorem, the matrix coefficients of
	this representation vanish at infinity.

	Since $\overline S$ is noncompact, we may choose a sequence $(s_n)$
	in $S$ that tends to infinity in $G$. As $y$ is $S$-invariant and
	$\pi_\varphi(y)\xi_\varphi\perp\xi_\varphi$, we obtain, for all
	$n\geq 1$,
	\[
		\varphi(y^*y)
		=
		\left\langle
		\pi_\varphi(y)\xi_\varphi,
		s_n\pi_\varphi(y)\xi_\varphi
		\right\rangle.
	\]
	The right-hand side tends to $0$ as $n\to\infty$, so $\varphi(y^*y)=0$.
	Since $\varphi$ is faithful, $y=0$, and
	therefore $x=\varphi(x)1$. Thus $M^S=\C1$.
\end{proof}

\begin{Pn}\label{Pn:isom_of_trivial}
	Let $S$ be a group. Suppose that $M$ is an $S$-von Neumann algebra and that $(X,\nu)$ is a trivial $S$-space. Then $$(L^\infty(X) \botimes M)^S  = L^\infty(X) \botimes M^{S}.$$
\end{Pn}
\begin{proof}
    The inclusion $L^\infty(X)\botimes M^S  \subseteq \left(L^\infty(X)\botimes M\right)^S$ is immediate. Conversely, let
    $F\in\left(L^\infty(X)\botimes M\right)^S$. For every normal
    functional $\omega\in L^\infty(X)_*$, set $x_\omega:=(\omega\otimes\id_M)(F)\in M$.
    Since $S$ acts trivially on $L^\infty(X)$ and $F$ is $S$-invariant,
    for every $s\in S$ we have
    \[
        s(x_\omega)
        =
        (\omega\otimes\id_M)\left((\id\otimes s)(F)\right)
        =
        (\omega\otimes\id_M)(F)
        =
        x_\omega.
    \]
    Thus $x_\omega\in M^S$ for every
    $\omega\in L^\infty(X)_*$. By 
    \cite[Exercise~12.4.36(v)]{KadisonRingroseIV92}, it follows that $F\in L^\infty(X)\botimes M^S$.
\end{proof}

\begin{Tm}\label{Tm:SU-fixed-points_are_commutative}
    Let $M$ be a $Q$-von Neumann algebra with a normal state $\varphi$
    and suppose $M^S=\C1_M$ for $S=Z(L)$. Let
    $N\subseteq L^\infty(Q/P_0)\botimes M$
    be a $Q$-invariant von Neumann subalgebra, and let
    $\psi=(\nu\otimes\varphi)|_N$.  
    Then
    \[
        N^{SU}
        =
        N\cap
        \left(
            L^\infty(Q/P_0)^{SU}\botimes\C1_M
        \right).
    \]
    In particular, $N^{SU}$ is commutative 
    and $\psi|_{N^{SU}}=\nu|_{N^{SU}}$.
\end{Tm}

\begin{proof}
    Using Lemma~\ref{La:TheDecomposition}, identify $Q/P_0$ with $L/P_0\times U$. Proposition~\ref{Pn:isom_of_prod} then gives an $S$-equivariant normal $*$-isomorphism 
    \[
        \Theta:
        \left(L^\infty(Q/P_0)\botimes M\right)^U
        \to
        L^\infty(Q/P_0)^U\botimes M.
    \]
    Moreover, by the last assertion of
    Proposition~\ref{Pn:isom_of_prod}, $\Theta$ fixes $L^\infty(Q/P_0)^U\botimes\C1_M$
    pointwise.

    It follows that
    \[
        \Theta\left(
            \left(L^\infty(Q/P_0)\botimes M\right)^{SU}
        \right)
        =
        \left(
            L^\infty(Q/P_0)^U\botimes M
        \right)^S \\
        =
        L^\infty(Q/P_0)^U\botimes M^S,
    \]
    where the second equality follows from
    Proposition~\ref{Pn:isom_of_trivial}, since $S$ acts trivially on
    $L/P_0$.

    By assumption, $M^S=\C1_M$.
    Hence
\[    \Theta\left(  \left(L^\infty(Q/P_0)\botimes M\right)^{SU} \right) = L^\infty(Q/P_0)^U\botimes\C1_M,\]
    but as $\Theta$ fixes the algebra on the right, we actually have
    \[
        \left(L^\infty(Q/P_0)\botimes M\right)^{SU}
        =
        L^\infty(Q/P_0)^U\botimes\C1_M.
    \]
    Finally, as $S$ acts trivially on $L/P_0$, we have  $L^\infty(Q/P_0)^U = L^\infty(Q/P_0)^{SU}$, and therefore
    $\left(L^\infty(Q/P_0)\botimes M\right)^{SU}
        =L^\infty(Q/P_0)^{SU}\botimes\C1_M$. Thus,
    \[
        N^{SU}=N\cap \left( L^\infty(Q/P_0)^{SU}\botimes\C1_M \right).
    \]
    Finally, on
    $L^\infty(Q/P_0)\botimes\C1_M$ we have $\nu\otimes\varphi=\nu$, hence $\psi|_{N^{SU}}=\nu|_{N^{SU}}$.
\end{proof}


Throughout the next two propositions, let $M$ be a $G$-von Neumann
algebra with a faithful invariant irreducible ergodic normal state
$\varphi$, let $P <G$ be a minimal parabolic subgroup of $G$ with $P_0$ the minimal parabolic subgroup opposite to $P$. Let $N\subseteq L^\infty(G/P_0)\botimes M$ be a $G$-invariant von Neumann subalgebra and set
$\Phi:=(\id_{L^\infty(G/P_0)}\otimes\varphi)|_N$ and
$R:=N\cap\left(L^\infty(G/P_0)\botimes\C1_M\right)$.

\begin{Pn}\label{Pn:parabolic}
    Let $P\leq Q<G$ be a proper parabolic subgroup with unipotent
    radical $U$, and let $Q_0$ be its opposite containing $P_0$. Set
    $L:=Q\cap Q_0$ and $S:=Z(L)$. If
    \[
        R\cap\left(L^\infty(L/P_0)\botimes\C1_M\right)=\C1,
    \]
    then $\Phi(N)\subseteq L^\infty(G/Q_0)$.
\end{Pn}

\begin{proof}
    Since $S=Z(L)$ has noncompact closure, Lemma~\ref{La:ncHM} gives $M^S=\C1_M$. Hence, by Theorem~\ref{Tm:SU-fixed-points_are_commutative}, $N^{SU}=N\cap\left(L^\infty(L/P_0)\botimes\C1_M\right)$. Since
    every element of the latter algebra belongs to $R$, the assumption
    gives $N^{SU}=\C1$.

    By Lemma~\ref{La:TheDecomposition}, $SU$ acts trivially on
    $L/P_0$ and SAT-ly on $U$. Since $N$ is $SU$-ergodic, Lemma~\ref{La:DecomposeToSAT},
    applied to the normal $SU$-equivariant UCP map
    $\Phi:N\to L^\infty(L/P_0)\botimes L^\infty(U)$, implies that
    $\Phi(N)\subseteq 1\otimes L^\infty(U)$.

    Under the identification $G/P_0\cong L/P_0\times U$, the quotient
    map $G/P_0\to G/Q_0$ is the projection onto the $U$-coordinate.
    Indeed, since $L\leq Q_0$, the coset $ulP_0$ maps to $uQ_0$ for
    all $u\in U$ and $l\in L$. The map $u\mapsto uQ_0$ identifies $U$
    with the conull image of the open $Q$-orbit.
    Therefore, $1\otimes L^\infty(U)=L^\infty(G/Q_0)$ as subalgebras
    of $L^\infty(G/P_0)$, so that $\Phi(N)\subseteq L^\infty(G/Q_0)$.
\end{proof}

\begin{Pn}\label{Pn:image_in_boundary}
    Suppose that $R=L^\infty(G/Q_0)$ for some parabolic subgroup
    $P_0\leq Q_0\leq G$. Then $\Phi(N)\subseteq R$.
\end{Pn}

\begin{proof}
    Suppose first that $Q_0<G$. Let $Q$ be the parabolic subgroup
    opposite to $Q_0$ and containing $P$, and write $Q=L\ltimes U$
    with $L=Q\cap Q_0$.
    Under the identification
    $G/P_0\cong L/P_0\times U$ from
    Lemma~\ref{La:TheDecomposition}, the quotient map
    $G/P_0\to G/Q_0$ is the projection onto the $U$-coordinate.
    Hence $R=L^\infty(G/Q_0)= 1 \otimes L^\infty(U)$
    and therefore $R\cap L^\infty(L/P_0)=\C1$.
    Proposition~\ref{Pn:parabolic} now gives
    $\Phi(N)\subseteq L^\infty(G/Q_0)=R$.

    Thus we may assume that $Q_0=G$, so that $R=\C1$. For every maximal
    parabolic subgroup $P\leq Q<G$, let $Q^{\op}$ be its opposite
    parabolic subgroup containing $P_0$. Since $R=\C1$,
    Proposition~\ref{Pn:parabolic} gives
    $\Phi(N)\subseteq L^\infty(G/Q^{\op})$ for every such $Q$.

    The Levi subgroups of the maximal parabolic subgroups containing
    $P$ generate $G$; see e.g.
    \cite[Proposition~I.1.2.2]{Margulis91}. Since each of these Levi
    subgroups is contained in the corresponding $Q^{\op}$, the
    subgroups $Q^{\op}$ also generate $G$. Consequently,
    \[
        \Phi(N)
        \subseteq
        \bigcap_Q L^\infty(G/Q^{\op})
        =
        \C1
        =
        R.
    \]
\end{proof}


\subsection{Proof of Theorem~\ref{Tm:ncNZ} and hence of Theorem~\ref{Tm:NZ}}

\begin{proof}[Proof of Theorem~\ref{Tm:ncNZ}]
    By Proposition~\ref{Pn:StatesAreEnough}, it suffices to prove the
    theorem when $H$ is one-dimensional. In this case $F=M^G=\C1_M$,
    so the assumption $1\otimes F\subseteq N$ is automatic, and
    $\varphi$ is a faithful normal invariant irreducibly ergodic state
    on $M$.

    For simplicity of notation, we work with $P_0$, the minimal
    parabolic subgroup opposite to $P$, in the role of $P$. Under a
    $G$-equivariant identification of $G/P$ with $G/P_0$, we identify
    $N$ with its image in $L^\infty(G/P_0)\botimes M$ and write
    $\nu_{P_0}$ for the pushforward of $\nu_P$. For each parabolic
    subgroup $Q_0$ containing $P_0$, let
    $\nu_{Q_0}$ be the pushforward of $\nu_{P_0}$ to $G/Q_0$. Set
    $\Phi:=\left(\id_{L^\infty(G/P_0)}\otimes\varphi\right)|_N$ and
    $R:=N\cap\left(L^\infty(G/P_0)\botimes\C1_M\right)$. Then
    $\psi=\nu_{P_0}\circ\Phi$.

    By the Schwarz inequality, for every $x\in N$,
    \[
        \Phi(x^*x)-\Phi(x)^*\Phi(x)
        =
        (\id_{L^\infty(G/P_0)}\otimes\varphi)
        \left((x-\Phi(x))^*(x-\Phi(x))\right).
    \]
    Hence an element $x\in N$ satisfies $x=\Phi(x)$ if and only if it
    belongs to the multiplicative domain of $\Phi$, where the converse follows from
    the faithfulness of
    $\id_{L^\infty(G/P_0)}\otimes\varphi$. Therefore $\BB(N)=R$.

    Since $R$ is a $G$-invariant von Neumann subalgebra of
    $L^\infty(G/P_0)$, there exists a parabolic subgroup
    $P_0\leq Q_0\leq G$ such that $R=L^\infty(G/Q_0)$. By
    Proposition~\ref{Pn:image_in_boundary}, $\Phi(N)\subseteq R$.

    Since $\Phi$ restricts to the identity on $R$, it follows that
    $\Phi:N\to R=\BB(N)$ is a normal $G$-equivariant conditional
    expectation. Denote this map by $E$. Since $\Phi^2=\Phi$, we have
    \[
        \psi\circ E
        =
        \nu_{P_0}\circ\Phi\circ\Phi
        =
        \nu_{P_0}\circ\Phi
        =
        \psi.
    \]

    Finally, we show that $Q_0=G$ if and only if $\psi$ is $G$-invariant. If $Q_0=G$, then $R=\C1$, and Proposition~\ref{Pn:image_in_boundary} gives $\Phi(N)\subseteq\C1$. Since $\Phi$ is $G$-equivariant, it follows that $\psi=\nu_{P_0}\circ\Phi$ is $G$-invariant.

    Conversely, if $Q_0<G$, then $R=L^\infty(G/Q_0)$ and $\Phi|_R=\id_R$.
    Hence the restriction of $\psi$ to $R$ is $\nu_{Q_0}$, which is not
    $G$-invariant. Therefore $\psi$ is not $G$-invariant.
\end{proof}

\begin{Rk}\em
Let $X$ be a $G$-space equipped with an irreducibly ergodic $G$-invariant probability measure $m$. For any $G$-factor $Y$ of $G/P \times X$, let $\lambda$ denote the pushforward of the product measure $\nu_P \times m$ to $Y$. Theorem~\ref{Tm:ncNZ} asserts that either $\lambda$ is $G$-invariant, or $Y$ is an extension of a nontrivial factor of the form $G/Q$, for some parabolic subgroup $P \leq Q < G$, in such a way that $\lambda$ is {\em relatively $G$-invariant} over $\nu_Q$. This structural result is due to Nevo and Zimmer~\cite[Theorem~1.2]{NevoZimmer02}, and generalizes their well-known {\em intermediate factor theorem}. See~\cite{NevoZimmer02} for more details.
\end{Rk}

\begin{Rk}\em\label{Rk:form_of_expectation}
The conditional expectations in Theorem~\ref{Tm:ncNZ} can be chosen
explicitly. For a unit vector $\xi\in H$, set
$\varphi_\xi(m):=\langle\xi,\varphi(m)\xi\rangle$, for all $m\in M$.
Then, identifying $\BB(N)=L^\infty(G/Q)\botimes\C1_M$ with
$L^\infty(G/Q)$, the conditional expectation $E_\xi:N\to\BB(N)$
constructed in the proof of Proposition~\ref{Pn:StatesAreEnough} is
given by
$E_\xi=(\id_{L^\infty(G/P)}\otimes\varphi_\xi)|_N$.

Indeed, if $q_\xi$ is as in Lemma~\ref{La:scalarization}, then the
scalar conditional expectation on
$N_\xi=(1\otimes q_\xi)N(1\otimes q_\xi)$ is given by
$y\mapsto(\id_{L^\infty(G/P)}\otimes\varphi_\xi)(y)\otimes q_\xi$ for all
$y\in N_\xi$.
Since $q_\xi$ is the support projection of $\varphi_\xi$, the map
$\id_{L^\infty(G/P)}\otimes\varphi_\xi$ gives the same result before
and after compression by $1\otimes q_\xi$.
In particular,
$(\id_{L^\infty(G/P)}\otimes\varphi_\xi)(N)
\subseteq L^\infty(G/Q)$.
\end{Rk}

\subsection{An intermediate factor theorem}\label{Sec:Intermediate_factor}

We now prove the intermediate factor theorem stated in Corollary~\ref{Cy:ncIFT}. The following lemma allows us to pass from the canonical expectation onto the boundary algebra to a tensor-product decomposition.

The following elementary splitting criterion is closely related to the characterization of tensor-product splittings due to Ge and Kadison~\cite{GeKadison96}.

\begin{La}\label{La:intermediate_tensor_splitting}
    Let $L$ and $R$ be von Neumann algebras, let $\rho$ be a faithful
    normal state on $R$, and let $N$ be an intermediate von Neumann subalgebra
    \[
    \mathbb C1_L\otimes R \subseteq N \subseteq L \botimes R.
    \]
    Set  $L_0:=\{x\in L:x \otimes1_R\in N\}$.
    If $(\id_L\otimes\rho)(N)\subseteq L_0$, then 
    \[
    N=L_0\botimes R.
    \]
\end{La}

\begin{proof}
    Since $N$ contains both $L_0\otimes1_R$ and $1_L\otimes R$,
    we have $L_0\botimes R\subseteq N$.

    For the converse containment, for each $r\in R$, define
    $\rho_r\in R_*$ by $\rho_r(x):=\rho(rx)$ for all $x\in R$.
    Note that the linear space $\{\rho_r:r\in R\}$ is norm dense in $R_*$: indeed, if $x\in R=(R_*)^*$ annihilates this space, then
    $\rho(rx)=0$ for every $r\in R$. Taking $r=x^* \in R$ and using
    faithfulness gives $x=0$, so the density follows from the
    Hahn--Banach theorem.

    Fix $x\in N$. We will show that $x \in L_0\botimes R$. For every $r\in R$, we have
    $(1_L\otimes r)x\in N$, and as $(\id_L\otimes\rho)(N)\subseteq L_0$, we therefore have
    \[
        (\id_L\otimes\rho_r)(x)=
        (\id_L\otimes\rho)((1_L\otimes r)x)
        \in L_0.
    \]
    By norm density and the norm continuity of
    $\omega\mapsto(\id_L\otimes\omega)(x)$, it follows that
    $(\id_L\otimes\omega)(x)\in L_0$ for every $\omega\in R_*$.
    By \cite[Exercise~12.4.36(v)]{KadisonRingroseIV92}, $x\in L_0\botimes R$.
    Thus $N\subseteq L_0\botimes R$, proving the equality.
\end{proof}

We are now ready to prove Corollary \ref{Cy:ncIFT}.
\begin{proof}[Proof of Corollary~\ref{Cy:ncIFT}]
    Let $\rho$ be the faithful normal invariant state appearing in
    Theorem~\ref{Tm:NZ}. By Remark~\ref{Rk:form_of_expectation},
    $(\id_{L^\infty(G/P)}\otimes\rho)(N)\subseteq L^\infty(G/Q)$. Lemma~\ref{La:intermediate_tensor_splitting}, with
    $L=L^\infty(G/P)$ and $L_0=L^\infty(G/Q)$, therefore gives
    $N=L^\infty(G/Q)\botimes M$.
\end{proof}

\section{A digestif: a geometric illustration for $\SL_3(\R)$}\label{Sec:Geometric_View}

To demonstrate the decomposition of $G/P_0$ described in the previous section, let us focus on the case $G=\SL_3(\R)$. Before that, we will briefly review the structure of parabolic subgroups of $\SL_n(\R)$.

Recall that a subgroup $Q \leq \SL_n(\R)$ is called {\em parabolic} if it is the stabilizer of a strictly increasing flag $F=\{0=V_0 \lneq V_1\lneq \dots \lneq V_k= \R^n\}$. It is called {\em minimal parabolic} if the flag is full. Clearly, for any minimal parabolic subgroup there are $2^{n-1}$ parabolic subgroups containing it, corresponding to all of the subflags of the given flag. If the flag is the standard full flag, that is 
$
F=\{0 \lneq \langle e_1 \rangle\lneq \langle e_1,e_2 \rangle \lneq \dots \lneq \R^n \},
$
where $e_1,e_2,\dots,e_{n}$ is the standard basis of $\mathbb R^n$, then the corresponding minimal parabolic subgroup is called the {\em standard minimal parabolic} subgroup, and parabolic subgroups containing it are called {\em standard parabolic}. The image of a parabolic subgroup $Q \leq \SL_n(\R)$ under the transpose map is obviously parabolic too; we denote it by $Q^t$. The group $\SL_n(\R)$ naturally acts on the set of all flags. The subset $\fF$ of full flags is invariant under this action; in fact, the action of $\SL_n(\R)$ on $\fF$ is obviously transitive.

Let us now focus on the special case $n=3$. The standard parabolic proper subgroups of $G=\SL_3(\R)$ are
\[
P=\begin{bmatrix}
* & * & *\\
0 & * & *\\
0 & 0  & *
\end{bmatrix},~~ 
Q=\left[
    \begin{array}{c c|c}
       * & *  & *\\
       * & * & *\\
      \hline
       0 &  0 & *
    \end{array}
    \right]~~\text{ and  }~~
Q'=\left[
    \begin{array}{c|c c}
       * & *  & *\\
       \hline
       0 & * & *\\
       0 & * & *
    \end{array}
    \right],
\]
where by these notations we obviously mean that each of $P$, $Q$ and $Q'$ is equal to the set of all matrices in $\SL_3(\R)$ with zeros in the zero-marked entries and any real number elsewhere.
We fix the notations of these specific standard parabolic subgroups of $\SL_3(\R)$ henceforward. Note that $P$ is the standard minimal parabolic subgroup, $Q$ is the stabilizer of the flag $F=\{0 \lneq \langle e_1,e_2 \rangle \lneq \R^3 \}$, and $Q'$ is the stabilizer of the flag $F=\{0 \lneq \langle e_1 \rangle \lneq \R^3 \}$.

We also wish to consider the parabolic subgroup $P_0$ that is the image of $P$ under the transpose map, easily seen to be the stabilizer of the full flag $F^t:=\{0 \lneq \langle e_3 \rangle \lneq \langle e_2,e_3 \rangle \lneq \R^3 \}$. The identification $\SL_3(\R)/P_0 \cong \SL_3(\R) F^t=\fF$ induces a natural topology on $\fF$. In fact, this identification gives $\fF$ a much richer structure than just that of a topological space, a structure of an algebraic variety, but we will make no use of it.

Now let $W$ be any $2$-dimensional subspace of $\R^3$. We say that a full flag $F=\{0 \lneq V_1\lneq V_2  \lneq  \R^3\} \in \fF$ is {\em generic with respect to $W$} (or {\em $W$-generic} in short) if its one-dimensional space $V_1$ intersects $W$ only at the origin. Let $\Phi_W$ be the continuous map defined on the open dense subspace $\fF_W$ of all $W$-generic flags onto the set of all lines in $W$, or equivalently onto the projective line $\bP(W)$, by $\Phi_W(F)=V_2 \cap W$ for all $F\in\fF_W$. 

Being even more specific, we fix $W_0:=\langle e_1, e_2 \rangle$, and denote $\Phi_{W_0}$ simply by $\Phi$. Since $Q$ is the stabilizer of the flag $\{0 \lneq W_0 \lneq \R^3 \}$, the orbit of the flag $F^t:=\{0 \lneq \langle e_3 \rangle \lneq \langle e_2,e_3 \rangle \lneq \R^3 \}$ under $Q$ is $\fF_{W_0}$.
Thus, with our convention that $X/P_0$ denotes the image of a subgroup
$X\leq G$ in $G/P_0$, we have
$\fF_{W_0}\cong Q/P_0$, and we can think of $\Phi$ as a map from $Q/P_0$ onto $\bP^1(\R)$. 
Note also that the concrete image of $\Phi$, the space of all lines in $W_0$, is $Q$-invariant, and that $\Phi$ is a $Q$-equivariant map.

In the proof of Theorem \ref{Tm:ncNZ}, we consider $G/P_0$ instead of $G/P$ as described in its formulation. By \cite[Lemma~IV.2.2 and \S IV.2.6]{Margulis91}, the $Q$-orbit $QP_0/P_0\cong Q/P_0$ is conull in $G/P_0$. Thus, modulo null sets, we may identify
$G/P_0$ with $Q/P_0$. We therefore allow ourselves to consider $\Phi$ as a function on $Q/P_0$ or on $G/P_0$. 

There is yet another natural way to view our map $\Phi$. 
The subgroup
\[
L=
\left[
    \begin{array}{c c|c}
       * & *  & 0 \\
       * & * & 0 \\
      \hline
       0  & 0   & *
    \end{array}
    \right]
\]
of $Q$ is obviously isomorphic to $\GL_2(\R)$. The kernel of the natural homomorphism $\pi:Q \to L$ is
the normal subgroup
\[
U=
\left[
    \begin{array}{c c|c}
      1 & 0  & *\\
      0  & 1 & *\\
      \hline
      0 & 0  & 1
    \end{array}
    \right]
\]
of $Q$, namely $Q=L \ltimes U$ and $\pi$ is just the ``mod $U$" map. This map is invariant under left translations by $U$ and, under the identification of $L$ with $Q/U$, it is $Q$-equivariant.

Now, $L/P_0$, namely the image of $L$ in $G/P_0$, is $L/(L\cap P_0)$. The homomorphism
$\pi:Q\to L$ therefore induces a $Q$-equivariant map $Q/P_0\to L/P_0$. The latter $Q$-space is easily seen to be isomorphic to $\bP^1(\R)$, and under this identification, the map obtained is
precisely $\Phi$. In other words, $\Phi$ is what the map ``mod $U$" does to the quotient $Q/P_0$.

Let $S$ denote the center of $L$. So the image of $SU$ under $\pi$ is $S$ and its kernel is $U$, and in particular,  $SU=S \ltimes U$. Now since $S=P_0 \cap SU$, we may restrict $\Phi$ into a map on $SU/S \subseteq Q/P_0$ whose image is trivial. Conversely, $SU/S$ is the inverse image of the trivial coset $eP_0$ under $\Phi$. Now $L$ acts transitively on the image of $\Phi$, and $\Phi$ is $Q$-, and in particular $L$-, equivariant, so we may therefore view any fiber of $\Phi$ as a copy of $SU/S$. The concrete action of $U$ on each fiber is then just the natural action of $U$ on $SU/S$, which is obviously simply transitive.

In fact, identifying $SU/S$ naturally as $\R^2$  and $U$ as $\R^2$, the action of $U$ on each fiber is nothing but the usual shift (of a vector in $\R^2$ by a vector in $\R^2$).

Keeping in mind this picture of the fibers, let us now look at the action of $L$. It permutes the fibers of $\Phi$ through its action on $L/P_0$ and acts on the $U$-coordinate by conjugation. Together with the translations by $U$, this gives the $Q=L\ltimes U$ action on the product, which naturally coincides with the original $Q$-action on $Q/P_0$.

Hence, we admit the following decomposition of $Q/P_0$ (and, measure-theoretically speaking, of $G/P_0$):
\[
    G/P_0 \cong Q/P_0 \cong \bP^1(\R)\times \R^2
\]
as $Q$-spaces.

Let us now see how our proof of the classical Nevo--Zimmer factor
theorem (Theorem~\ref{Tm:classicNZ}) looks in these coordinates.
Let $X$ be a $G$-space with an irreducibly ergodic $G$-invariant
probability measure $m$. Since $G=\SL_3(\R)$ is simple, this is just
an ergodic pmp action. Write $B=G/P_0$, with the stationary boundary
measure $\nu_{P_0}$ given by the pushforward of $\nu_{G/P}$ from the
introduction. Let $p:X\times B\to Y$ be a factor map for the diagonal
action, with $\nu_Y=p_*(m\times\nu_{P_0})$.

Fix a flag $b\in B$, choose $x$ according to $m$, and send the pair
to $p(x,b)$ in $Y$. For $f\in L^\infty(Y)$ this gives the average
$\phi_Y(f)(b)=\int_X f(p(x,b))\dd m(x)$ for almost every $b\in B$.
The invariance of $m$ makes $\phi_Y$ $G$-equivariant, and integrating
over the flags gives
$\nu_{P_0}\circ\phi_Y=\nu_Y$. Thus $\phi_Y$ is the Poisson transform
from the introduction.

The maximal boundary factor $C=\BB(Y)$ is the largest factor of $Y$
that can already be read from the flag alone. We want to show that
the distribution of $p(x,b)$ depends on $b$ only through its image in
$C$. Suppose first that $C$ is the space of lines, the quotient
$G/Q^t$. Under the product identification above, each flag $b$ in the open
$Q$-orbit has coordinates $b=(\ell,u)$,
where $\ell=V_2\cap W_0$ and $u=(u_1,u_2)$ determines the line
$V_1=\langle e_3+u_1e_1+u_2e_2\rangle$. The map to $C$ keeps this line
and forgets the plane.

The group $SU$ fixes $\ell$ and acts on $u$ by translations and
dilations, making $U$ a SAT space. To see what $SU$ fixes on $Y$,
pull an invariant function back to $X\times B$. In the coordinates
$(u^{-1}x,\ell,u)$, $U$ translates the last coordinate and fixes the
other two. The group $S$ acts on $u^{-1}x$ as it acts on $X$. Since
$S$ is noncompact, Howe--Moore (Lemma~\ref{La:ncHM}) makes this action
ergodic, so the pullback depends only on $\ell$. As a flag function
coming from $Y$, it is also a function on $C$, hence of $u$. It must
therefore be constant, and $Y$ is $SU$-ergodic.

Choose a probability measure in the measure class of the projective
line. For each $f\in L^\infty(Y)$, average $\phi_Y(f)(\ell,u)$ over a set
of positive measure, with the measure on that set normalized to have
mass one. Since $SU$ fixes
$\ell$, each such average
gives an $SU$-equivariant map from $L^\infty(Y)$ to $L^\infty(U)$. As
$Y$ is $SU$-ergodic and $U$ is SAT, Theorem~\ref{Tm:unique_B_state}
makes all these averages agree. As in Lemma~\ref{La:DecomposeToSAT},
this forces $\phi_Y(f)$ to depend only on $u$, and hence only on the
line $V_1$.

The corresponding product decomposition for $Q'$ gives the plane case.
If $C$ is a point, we apply the argument to both $Q$ and $Q'$. Then
$\phi_Y(f)$ depends only on the line and only on the plane, so it is
constant by Proposition~\ref{Pn:image_in_boundary}.
If $C$ is the full flag space, $\phi_Y(f)$ is already a function on $C$.

In every case, $\phi_Y(f)$ gives a function $Ef$ on $C$ for every
$f\in L^\infty(Y)$.
The map $E$ fixes the functions on $C$ and satisfies
$\nu_C\circ E=\nu_{P_0}\circ\phi_Y=\nu_Y$, where $\nu_C$ is the
pushforward of $\nu_{P_0}$ to $C$. This is the desired $G$-equivariant
conditional expectation. In measure terms, the distributions we got
by choosing $x$ according to $m$ are the equivariant conditional
measures of $\nu_Y$ over $C$. This gives the relative $G$-invariance
in the classical theorem.

\bibliographystyle{abbrv}
\bibliography{refs}  
\end{document}